\documentclass[3p]{elsarticle}
\usepackage{graphicx,lmodern}
\usepackage{subcaption}
\usepackage{enumitem}
\usepackage{caption}
\usepackage[colorlinks=true, linkcolor=blue, citecolor=blue, urlcolor=blue]{hyperref}
\usepackage{xcolor}
\usepackage{natbib}
\definecolor{ling}{RGB}{140,70,170}

\newtheorem{theorem}{Theorem}[section]
\newtheorem{lemma}[theorem]{Lemma}
\newtheorem{proposition}[theorem]{Proposition}
\newtheorem{remark}[theorem]{Remark}

\newtheorem{example}[theorem]{Example}

\newproof{proof}{Proof}                 
\newproof{proof*}{Proof (sketch)}       
\usepackage{amssymb}
\usepackage{amsmath}

\begin{document}

\begin{frontmatter}

\title{Interface control for prescribed burning in a wildfire model}
\author[1]{Ruey-An Shiu}
\author[2]{Ling Ma}
\author[2]{Roberto Guglielmi}

\affiliation[1]{
    organization={Department of Electrical and Computer Engineering, Carnegie Mellon University},
    city={Pittsburgh},
    state={PA},
    country={USA}
}

\affiliation[2]{
    organization={Department of Applied Mathematics, University of Waterloo},
    city={Waterloo},
    state={ON},
    country={Canada}
}

% \author[1]{}
% \address[1]{}
\begin{abstract}
We develop an interface-feedback strategy for prescribed burning in a
reaction--diffusion--advection wildfire model coupling temperature and fuel.
The domain is divided into a prescribed fuel-depletion region and its exterior,
and control acts only through a balanced conductive Neumann flux on their
common interface, with separate temperature traces on its two sides.
Our objective is to exhaust the fuel in the designated region while
limiting the amount of fuel consumed in the exterior.
The controller combines a slowly decaying heating profile with constant-gain
feedback from the positive part of the exterior temperature deviation at
the interface. For bounded wind, we establish fuel exhaustion in
$L^\infty$ under an integral condition on the heating profile and
ambient recovery in $L^2$. We also estimate the amount of fuel
consumed in the exterior. For steady wind and sufficiently strong cooling
in both regions, we characterize fuel exhaustion at almost every
initially fueled point and determine the critical amplitude for
inverse-logarithmic heating. At this amplitude the limit superior of the exterior
$L^2$ error multiplied by $\log(e+t)$ is minimal among nonincreasing profiles that exhaust the fuel uniformly.
Numerical simulations illustrate the effects of the controller under
both exterior and central ignition scenarios.
\end{abstract}

\end{frontmatter}

\section{Introduction}

Recent wildfires in California illustrate the growing severity of large-scale
fire events and the need for more effective methods to reduce their impact. Anthropogenic warming has
been identified as a major contributor to the rise in California fire activity
over recent decades \cite{williams2019observed, goss2020climate}, and warming
and drying trends across western forests have lengthened fire seasons and
increased the total area burned by wildfires \cite{abatzoglou2016impact}. In
this context, developing mathematical models that not only predict wildfire
spread but also support effective containment strategies has become an
important scientific challenge. In this paper we study how to burn the fuel in a prescribed
region while preserving as much of the surrounding fuel as possible.

Mathematical models have played an important role in wildfire prediction.
Empirical and quasi-empirical models relate the rate of spread to fuel, wind,
and slope, following the tradition of Rothermel
\cite{rothermel1972mathematical}. Geometric models represent the fire through
its perimeter and evolve this front in time, either through elliptical growth
rules or level-set methods \cite{richards1990elliptical, mallet2009modeling}.
Physical models seek to resolve combustion and transport processes more
directly, ranging from multiphase formulations based on irreversible
thermodynamics, to reaction--diffusion balances for heat and fuel with radiative
effects, to coupled fire-atmosphere simulators
\cite{asensio2002wildland, mandel2011coupled}. These approaches have been
surveyed by Weber for physical models \cite{weber1991modelling} and by Sullivan
in a three-part review of wildfire spread modeling
\cite{sullivan2009wildland, sullivan2009empirical, sullivan2009simulation}.
For containment, however, the essential question is not only where the fire will
spread, but how an intervention can alter the fuel available along its path.

This observation motivates the use of a model in which fuel depletion is part of
the dynamics. We work with the heat-and-fuel reaction--diffusion--advection system
studied in~\cite{mandel2008wildland} and the references therein
and placed under boundary control by \cite{camil2025boundary}.
In this model, temperature and fuel are coupled through an Arrhenius
combustion law. Since the reaction rate is proportional to the available fuel,
combustion stops where the fuel has been exhausted.
This property allows us to create a fuel-depleted region dynamically.
Morgan~\cite{morgan} studied the decay of small solutions in the absence of wind.
Reisch et al.~\cite{reisch} studied the interplay between advection,
diffusion and reaction, and Mitra et al.~\cite{mitra} investigated the
effect of heat loss on the propagation of wildfire fronts.

A firebreak is one of the oldest tools of fire management. It may be produced
by clearing vegetation, or by burning the fuel in advance under controlled
conditions, as in prescribed burning~\cite{fernandes}. The width of
a firebreak needed to arrest a propagating front was studied numerically
in~\cite{burger}. This paper formulates prescribed burning as a
feedback-control problem. We designate a region of the domain, called
the fuel-depletion region, and act only through the heat flux across the
interface separating it from the exterior. The imposed conductive interface
flux is conservative. The heat supplied to one side is extracted from
the other. The controller combines a slowly decaying heating profile, which
intentionally consumes the fuel in the designated region, with a feedback
term based on the positive part of the exterior temperature
deviation at the interface, which supports ambient recovery in
the exterior.

Boundary feedback has been used to stabilize
reaction--advection--diffusion systems~\cite{krstic}.
The closest work to ours is \cite{camil2025boundary}, which uses the same
heat-and-fuel model and designs boundary feedback laws for ambient recovery
under both known and unknown wind. That work addresses the recovery objective
alone. There the controlled boundary encloses the region to be
protected. Here it encloses the region to be burned. The present paper
adds a second objective, namely, fuel exhaustion in the designated
region. This requires a different controller and a different analysis,
because the controller must supply enough heat to make the combustion
integral in the designated region diverge, while still allowing the
exterior temperature to return to ambient.

We make four main contributions. First, for bounded wind, we design
a conductively balanced Neumann interface feedback using the
positive part of the exterior temperature deviation at the interface
that simultaneously exhausts the fuel in the fuel-depletion
region and returns the exterior temperature to ambient.
The gain is constant and requires no measurement of the wind.
Second, we derive quantitative estimates for fuel exhaustion and exterior
recovery. Third, we bound the amount of fuel consumed in the exterior
and prove that all its fuel is preserved if the initial exterior temperature
is at or below ambient. Finally, for steady wind and sufficiently strong
cooling in both regions, we characterize local fuel exhaustion and determine
the least asymptotic thermal cost of uniform fuel exhaustion.

The paper proceeds as follows. Section~\ref{sec:model} introduces the wildfire
model, the fuel-depletion region, and the controlled interface flux.
Section~\ref{sec:results} states the standing assumptions and proves the main
results. Section~\ref{sec:sharp} establishes the logarithmic threshold
and the corresponding recovery cost. Section~\ref{sec:numerics} presents
numerical experiments. Section~\ref{sec:conclusion} concludes the paper.

\section{Formulation of the control problem}\label{sec:model}
\subsection{Geometry, wildfire model, and interface actuation}
Let $\Omega\subset\mathbb{R}^2$ be a connected, bounded domain with
$C^2$ boundary. Let \(W\Subset\Omega\) be a connected \(C^2\) fuel-depletion subdomain such
that \(O:=\Omega\setminus\overline W\) is connected, and write
\(\Gamma:=\partial W\) for the interface. We consider the wildfire propagation model studied
in \cite{mandel2008wildland,camil2025boundary}, whose state variables are the temperature
$T=T(x,t)$ and the fuel mass fraction $S=S(x,t)\in[0,1]$. Their dynamics are governed by
\begin{align}
    \frac{\partial T}{\partial t}
    &= \epsilon\Delta T-v\cdot\nabla T
       +A\bigl(Sr(T)-C(T-T_a)\bigr),
       && \text{in } (\Omega\setminus\Gamma)\times(0,\infty), \label{eq:T}\\
    \frac{\partial S}{\partial t}
    &= -C_SSr(T),
       && \text{in } (\Omega\setminus\Gamma)\times(0,\infty), \label{eq:S}
\end{align}
with initial conditions
\begin{equation}
    T(x,0)=T_0(x),\qquad
    S(x,0)=S_0(x)\in[0,1],
    \qquad x\in\Omega,
    \label{eq:initial_conditions}
\end{equation}
where the combustion rate follows the
Arrhenius law
\[
    r(T) =
    \begin{cases}
        \exp \bigl(-\gamma/(T-T_a)\bigr), & T > T_a,\\[2pt]
        0, & T \le T_a.
    \end{cases}
\]
The model parameters are listed below.
\begin{itemize}[nosep]
    \item $\epsilon>0$: thermal diffusivity.
    \item $v=v(x,t)\in\mathbb{R}^2$: wind velocity field.
    \item $A>0$: reaction heat-release coefficient.
    \item $C>0$: Newtonian cooling coefficient, with cooling rate $AC$.
    \item $T_a>0$: ambient temperature.
    \item $\gamma>0$: activation temperature.
    \item $C_S>0$: fuel-consumption rate coefficient.
\end{itemize}

Let $n_W$ denote the
outward unit normal to $W$, let $n_O=-n_W$ denote the outward unit normal to $O$ along
$\Gamma$, and let $\nu$ denote the outward unit normal to $\Omega$.
We denote by
$
T_W:=T|_W,
T_O:=T|_O
$
the restrictions of the temperature to \(W\) and \(O\), respectively.
On the interface $\Gamma$, we actuate the temperature through the Neumann interface conditions
\begin{equation}\label{eq:bc-gamma}
\frac{\partial T_W}{\partial n_W}
=\beta_\Gamma,
\qquad
\frac{\partial T_O}{\partial n_O}
=-\beta_\Gamma,
\quad\text{for a.e. }(x,t)\in\Gamma \times (0, \infty),
\end{equation}
where $\beta_\Gamma:\Gamma\times(0,\infty)\to\mathbb{R}$ is the control input.
These conditions conserve the conductive heat
flux across $\Gamma$, since
\begin{equation}\label{eq:bc-conserve}
-\epsilon\frac{\partial T_W}{\partial n_W}
-\epsilon\frac{\partial T_O}{\partial n_O}=0,
\quad\text{for a.e. }(x,t)\in\Gamma \times (0, \infty).
\end{equation}
On the outer boundary $\partial\Omega$, we impose
\begin{equation}\label{eq:bc-outer}
    \frac{\partial T_O}{\partial \nu} = 0,
    \qquad\text{for a.e. } (x,t)\in\partial\Omega \times (0, \infty),
\end{equation}
so that the outer boundary is insulated against conductive heat transfer.

{We interpret $\Gamma$ as an idealization of a thin active control layer.
The traces $T_W|_\Gamma$ and $T_O|_\Gamma$ represent the temperatures
on its two faces and need not coincide.}
For $\beta_\Gamma>0$, the layer transfers heat from $O$ to $W$ at the rate
$\epsilon\beta_\Gamma$ per unit length of $\Gamma$. This balance applies only to conduction.

\subsection{Deviation formulation and control objectives}
We introduce the temperature deviation
from ambient
$
\widetilde{T} := T - T_a .
$
The model
\eqref{eq:T}--\eqref{eq:S} together with the boundary conditions
\eqref{eq:bc-gamma}--\eqref{eq:bc-outer} can be rewritten equivalently as
\[
    (\Sigma):\quad
    \left\{
    \begin{aligned}
        \frac{\partial\widetilde{T}}{\partial t}
            &= \epsilon\Delta\widetilde{T} - v\cdot\nabla\widetilde{T}
               + A\bigl(S\,\widetilde r (\widetilde{T}) - C\widetilde{T}\bigr)
               && \text{in } (\Omega\setminus\Gamma)\times(0,\infty),\\[2pt]
        \frac{\partial S}{\partial t}
            &= -C_S\,S\, \widetilde  r (\widetilde{T})
               && \text{in } (\Omega\setminus\Gamma)\times(0,\infty),
    \end{aligned}
    \right.
\]
where
\[
    \widetilde r(\widetilde T):=r(\widetilde T +T_a) =
    \begin{cases}
        \exp \bigl(-\gamma/\widetilde  T\bigr), & \widetilde T > 0,\\[2pt]
        0, & \widetilde T \le 0,
    \end{cases}
\]
with the boundary conditions
\begin{align*}
 \frac{\partial \widetilde{T}_W}{\partial n_W}&=\beta_\Gamma,\qquad
 \frac{\partial \widetilde{T}_O}{\partial n_O}=-\beta_\Gamma,
 &&\text{for a.e. }(x,t)\in\Gamma\times(0,\infty),\\
 \frac{\partial\widetilde T_O}{\partial\nu}&=0,
 &&\text{for a.e. }(x,t)\in\partial\Omega\times(0,\infty),
\end{align*}
and the initial conditions $\widetilde{T}(\cdot,0)=T_0-T_a$, $S(\cdot,0)=S_0$,
    $S_0\in L^\infty(\Omega;[0,1]).$

The aim of prescribed burning is to consume the fuel in $W$ while
preserving as much fuel as possible in $O$.
We seek a feedback law for the interface input $\beta_\Gamma$ that
achieves the following objectives:
\begin{enumerate}[label=\textnormal{(P\arabic*)}]
    \item Fuel exhaustion in the fuel-depletion region: $\|S(\cdot,t)\|_{L^\infty(W)}\to 0
\,\, \text{as }t\to\infty$.
    \item Ambient recovery in the exterior region:
    $\|\widetilde{T}(\cdot,t)\|_{L^2(O)}\to0$ as $t\to\infty$.
\end{enumerate}
To measure the effect of the burn on the surrounding region, we introduce
the amount of fuel consumed up to time $t$,
\[
 B_D(t)=\int_D(S_0(x)-S(x,t))\,dx,\qquad D=W,O .
\]
If $O$ is initially at or below ambient temperature, we seek to preserve
all its fuel, i.e., $B_O(t)=0$ for all $t\ge0$. When a fire is initially
present in $O$, we estimate $B_O(t)$ in terms of the initial data
and the feedback gain. The norm in (P2) measures the thermal cost of the
intervention, since it accounts for deviations both above and below ambient.

Since the fuel equation is an ordinary differential equation in time for almost every fixed $x$, its solution is
\begin{equation}\label{eq:Sintegral}
    S(x,t)=S_0(x)\exp \left(-C_S\int_0^t \widetilde r (\widetilde{T}(x,s) )\,ds\right).
\end{equation}
Consequently, for almost every $x$ such that \(S(x,0)>0\),
\begin{equation}\label{eq:exhaust-iff}
    \lim_{t\to\infty}S(x,t)=0 \quad\Longleftrightarrow\quad
    \int_0^\infty \widetilde r \bigl(\widetilde{T}(x,s)\bigr)\,ds=+\infty.
\end{equation}
{ By \eqref{eq:exhaust-iff}, fuel exhaustion at points where
$S_0(x)>0$ is equivalent to the combustion rate
$\widetilde r(\widetilde T(x,\cdot))$ being nonintegrable in time.
Thus the heating must sustain a temperature level in $W$ for which
the accumulated combustion diverges.
Meanwhile, ambient recovery requires
$\|\widetilde T(\cdot,t)\|_{L^2(O)}\to0$ as $t\to\infty$,
as specified in (P2)}. The conserved interface flux
\eqref{eq:bc-conserve} couples these objectives. Any heat supplied to sustain
combustion in $W$ is extracted through the common interface $\Gamma$ and
therefore creates an exterior boundary forcing.

A constant prescribed heating input can keep the exterior below
ambient temperature, whereas without prescribed heating there is no
mechanism that guarantees fuel depletion in $W$.
We therefore choose a prescribed heating input that
tends to zero and decays slowly enough for the integral
in \eqref{eq:exhaust-iff} to diverge.

\section{Main results}
\label{sec:results}
In this section, we state the assumptions and prove the main closed-loop guarantees. The main result consists of two parts.
First, fuel exhaustion is achieved in the fuel-depletion region \(W\). Second, the temperature in the exterior region \(O\) converges to the ambient temperature despite the fire, the wind, and the controlled interface exchange. We first recall an inequality used in the subsequent analysis.

\subsection{Closed-loop guarantees}
\begin{lemma}[Generalized Friedrichs inequality]\phantomsection\label{lem:gen-fried}
Let $D\subset\mathbb{R}^2$ be a connected bounded Lipschitz domain and let
$\Gamma_1\subset\partial D$ have positive surface measure. Then there is a
constant $C_F=C_F(D,\Gamma_1)>0$ such that
\begin{equation}\label{eq:gen-fried}
    \int_D u^2\,dx
    \le C_F\left(
       \int_D|\nabla u|^2\,dx+\int_{\Gamma_1}u^2\,d\sigma
    \right),
    \qquad \forall u\in H^1(D).
\end{equation}
\end{lemma}

\begin{proof}
See Appendix~\ref{proof:gen-fried}.
\end{proof}

Throughout Sections~\ref{sec:results} and~\ref{sec:sharp}, we assume
that the wind $v$ is bounded and measurable and that $\widetilde T_0\in L^\infty(\Omega)$.
We write $\bar v=\|v\|_\infty$.

We now specify the boundary controller. Choose a prescribed heating profile
$\beta_0\in C^1([0,\infty);[0,\infty))$
that is nonincreasing and satisfies $\beta_0(t)\to0$ as $t\to\infty$.
We prescribe the interface flux through the feedback law
\begin{equation}\label{eq:controller}
 \beta_\Gamma(x,t)=\beta_0(t)+k_\Gamma(x,t)
     \bigl(\widetilde T_O|_\Gamma(x,t)\bigr)^+,
 \qquad (x,t)\in\Gamma\times(0,\infty),
\end{equation}
where $z^+:=\max\{z,0\}$.
The negative part $z^-:=\max\{-z,0\}$ will be used later in the exterior
recovery analysis. The gain $k_\Gamma$ is nonnegative, bounded and measurable.
We write $\bar k=\|k_\Gamma\|_\infty$.
The estimates below allow any such gain subject to the stated lower bounds.
We propose the constant gain
\begin{equation}\label{eq:gain}
 k_\Gamma(x,t)\equiv1.
\end{equation}

The two components serve complementary purposes.
The prescribed input $\beta_0(t)$ supplies heat to $W$. The
admissibility conditions stated below ensure fuel exhaustion
while allowing the input to vanish asymptotically.
The feedback term $k_\Gamma(\widetilde T_O|_\Gamma)^+$, with the gain chosen
according to \eqref{eq:gain}, makes the quadratic interface
contribution to the positive-part exterior energy estimate nonpositive,
thereby supporting ambient recovery in $O$. Moreover, $\beta_\Gamma\ge\beta_0$
regardless of the exterior trace.

We first estimate the amount of fuel consumed in $O$.
For $D=W,O$, let
\[
 S_{D,*}=\|S_0\|_{L^\infty(D)},\qquad
 \kappa_D=AC-\frac{A S_{D,*}}{\gamma e},\qquad
 M=\|(\widetilde T_0)^+\|_{L^\infty(O)}.
\]
For a constant $k_0\ge0$, let $z=z_{k_0}$ solve
\[
 \begin{aligned}
 \partial_t z-\epsilon\Delta z+v\cdot\nabla z+\kappa_O z&=0
   &&\text{in }O, \qquad z(\cdot,0)=(\widetilde T_0)^+|_O,\\
 \partial_{n_O}z&=-k_0 z
   &&\text{on }\Gamma,\qquad \partial_\nu z=0\quad\text{on }\partial\Omega .
 \end{aligned}
\]

\begin{proposition}[Fuel consumption in the exterior]\phantomsection\label{prop:outside}
If $0\le k_0\le k_\Gamma$ almost everywhere, then
$0\le\widetilde T_O^+\le z_{k_0}\le M e^{-\kappa_O t}$ and
\begin{equation}\label{eq:loss}
 B_O(t)\le\int_O S_0(x)\left[1-\exp\left(-C_S\int_0^t
       \widetilde r(z_{k_0}(x,s))\,ds\right)\right]dx .
\end{equation}
\end{proposition}

\begin{remark}\phantomsection\label{rem:outside}
The bound in \eqref{eq:loss} is nonincreasing in $k_0$.
If $O$ is initially at or below ambient temperature,
all the fuel in $O$ is preserved, regardless of the sign of $\kappa_O$.
\end{remark}

We next consider ambient recovery in $O$. Let $C_F(O,\Gamma)$ be the
constant provided by Lemma~\ref{lem:gen-fried}.
For $0<\epsilon_1\le\epsilon$, set
\begin{equation}\label{eq:energy-rate}
 \alpha=2\kappa_O+\frac{2(\epsilon-\epsilon_1)}{C_F(O,\Gamma)}
                 -\frac{\bar v^2}{2\epsilon_1}.
\end{equation}

\begin{theorem}[Ambient recovery]\phantomsection\label{thm:recovery}
For any bounded measurable wind and bounded nonnegative gain, \textup{(P2)}
holds whenever $\beta_0(t)\to0$. If, in addition, either
\textup{(i)} $\kappa_O>0$ or
\textup{(ii)} $\alpha>0$ and $k_\Gamma\ge1-\epsilon_1/\epsilon$ a.e.\
for some $0<\epsilon_1\le\epsilon$, then there are $K,\omega>0$ such that
\begin{equation}\label{eq:temesti}
 \|\widetilde T_O(\cdot,t)\|_{L^2(O)}
 \le K\big(\beta_0(t/2)+e^{-\omega t}\big),\qquad t\ge0 .
\end{equation}
\end{theorem}

For fuel exhaustion in $W$, we first establish a lower bound on the
temperature generated by the prescribed heating profile.
For $a\in\mathbb R$ write $L_a=-\epsilon\Delta+v\cdot\nabla+a$.

\begin{proposition}[Temperature lower bound in $W$]\phantomsection\label{prop:floor}
Let $0\le H\in H^1(W)\cap L^\infty(W)$ satisfy $L_{AC}H\le0$ in $W$
and $\partial_{n_W}H\le1$ on $\Gamma$ in the variational sense. Then
\begin{equation}\label{eq:floor}
 \widetilde T_W(x,t)\ge \beta_0(t)H(x)-K_1 e^{-ACt},\qquad
 K_1=\|(\beta_0(0)H-\widetilde T_0)^+\|_{L^\infty(W)} .
\end{equation}
\end{proposition}

For $H$ and $K_1$ as in Proposition~\ref{prop:floor} and $c_T>0$, set
\begin{equation}\label{eq:Phi}
 \Phi_{c_T}(t)=\int_0^t\widetilde r(c_T\beta_0(s))\,ds,\qquad
 D_H=\frac{4e^{-2}K_1}{\gamma AC}.
\end{equation}

The fuel exhaustion result is stated as follows.
\begin{theorem}[Uniform fuel depletion]\phantomsection\label{thm:main}
Let $F\subseteq W$ be measurable with $|F|>0$ and
$0<c_T\le\operatorname*{ess\,inf}_F H$. For a.e.\ $x\in F$ and all $t\ge0$,
\begin{equation}\label{eq:fuel-rate}
 S(x,t)\le S_0(x)\exp\!\big(C_SD_H-C_S\Phi_{c_T}(t)\big).
\end{equation}
If $F$ contains almost every initially fueled point in $W$ and
$\Phi_{c_T}(t)\to\infty$, then \textup{(P1)} holds.
\end{theorem}
\begin{remark}\phantomsection\label{rem:timescales}
The estimates reflect two different time scales. Under either rate condition in Theorem~\ref{thm:recovery}, the exterior temperature is
controlled by the delayed profile $\beta_0(t/2)$ and an exponentially
decaying term,
whereas fuel depletion is governed by the exponential integral
$\exp\bigl(-C_S\Phi_{c_T}(t)\bigr)$ when $\Phi_{c_T}(\infty)=\infty$.
\end{remark}

\subsection{Examples of admissible and inadmissible profiles}
\label{subsec:examples}
Take $0<c_T\le\operatorname*{ess\,inf}_W H$ as in Theorem~\ref{thm:main}
and write $\Phi=\Phi_{c_T}$. We call a profile admissible if $\Phi(t)\to\infty$.
Under either rate condition of Theorem~\ref{thm:recovery},
every admissible profile $\beta_0$ yields fuel exhaustion and exterior recovery,
with the estimates \eqref{eq:fuel-rate} and \eqref{eq:temesti}, respectively.
We now give several admissible heating profiles together with one inadmissible class.
Throughout the examples, we write
\(
    \xi:=\frac{\gamma}{c_T},\qquad
    p:=\frac{\xi}{b}=\frac{\gamma}{c_T b},
\)
where $b>0$ denotes the amplitude of the heating profile.
The three logarithmic profiles satisfy $\beta_0(t/2)\sim\beta_0(t)$.
\begin{example}[Single logarithm]\phantomsection\label{ex:log}
Let $\beta_0(t)=\frac{b}{\log(e+t)}$ with  $b>\frac{\gamma}{c_T}$ so that $p<1$. Then
$\exp \left(-\frac{\xi}{\beta_0(t)} \right)=(e+t)^{-p}$, $\Phi(t)\sim \frac{t^{1-p}}{1-p}$. Consequently, 
\[
    \|\widetilde{T}(\cdot,t)\|_{L^2(O)}
    \lesssim\frac{1}{\log t},
    \qquad
    \|S(\cdot,t)\|_{L^\infty(W)}
    \lesssim
    \exp\!\Bigl(-\frac{C_S}{1-p}\,t^{1-p}\Bigr).
\]
This profile gives logarithmic exterior recovery and stretched-exponential
fuel depletion bounds.
At $b=\gamma/c_T$ one instead has $\Phi(t)=\log((e+t)/e)$, and hence
$\|S(t)\|_{L^\infty(W)}\lesssim(e+t)^{-C_S}$. The sufficient amplitude depends on the chosen lower bound $H$. Section~\ref{sec:sharp} identifies the exact threshold under additional assumptions.
\end{example}

\begin{example}[Inverse square-root logarithm]\phantomsection\label{ex:sqrtlog}
Let
$
    \beta_0(t)=\frac{b}{\sqrt{\log(e+t)}} .
$
Then
$$
    \exp\left(\frac{-\xi}{\beta_0(t)}\right)
    =
    \exp\!\left(-\frac{\xi}{b}\sqrt{\log(e+t)}\right),
$$
which decays more slowly than $t^{-\delta}$ for every $\delta>0$. Hence, for every $b>0$,
$\Phi(t)\ge t\,\exp(-p\sqrt{\log(e+t)})$ and
\[
    \|\widetilde{T}(\cdot,t)\|_{L^2(O)}
  \lesssim
    \frac{1}{\sqrt{\log t}},
    \qquad
    \|S(\cdot,t)\|_{L^\infty(W)}
    \lesssim
    \exp\!\Bigl(-C_S\,t\,\exp(-p\sqrt{\log(e+t)})\Bigr).
\]
\end{example}

\begin{example}[Iterated logarithm]\phantomsection\label{ex:loglog}
Let $\beta_0(t)=\frac{b}{\log\log(\exp(e)+t)}$. Then
$  \exp(-\frac{\xi}{\beta_0})=(\log(\exp(e)+t))^{-p}$, and therefore
$\Phi(t)\ge \frac{t}{(\log(\exp(e)+t))^p}$. Consequently, 
\[
    \|\widetilde{T}(\cdot,t)\|_{L^2(O)}
    \lesssim \frac{1}{\log\log t},
    \qquad
    \|S(\cdot,t)\|_{L^\infty(W)}
    \lesssim
    \exp\!\Bigl(-\frac{C_S\,t}{(\log(\exp(e)+t))^{p}}\Bigr).
\]
This profile is admissible for every $b>0$.
The exterior recovery bound decays more slowly than in Example~\ref{ex:log},
whereas the fuel depletion bound is nearly exponential up to logarithmic corrections.
\end{example}
For $p<1$ in the first example, integration gives
$\Phi(t)=((e+t)^{1-p}-e^{1-p})/(1-p)$.
In Examples~\ref{ex:sqrtlog} and~\ref{ex:loglog}, $\Phi'$ is nonincreasing, so
$\Phi(t)=\int_0^t\Phi'(s)\,ds\ge t\Phi'(t)$. The fuel estimates follow from Theorem~\ref{thm:main}.
\begin{example}[Power-law profiles are inadmissible]\phantomsection\label{ex:power}
Let $\beta_0(t)=b(1+t)^{-\sigma}$ with $b>0$ and $\sigma>0$. Then
\(
     \exp\Bigl(-\frac{\xi}{\beta_0(t)}\Bigr)
    =
    \exp\Bigl(-(\xi/b)(1+t)^\sigma\Bigr)
\)
is integrable, so $\Phi(\infty)<\infty$ and the divergence condition $\Phi(t)\to\infty$ fails.
Thus such profiles decay too fast to guarantee fuel exhaustion by the present
argument.
Under the assumptions of Section~\ref{sec:sharp}, we show that a positive amount of fuel remains at almost every initially fueled point.
\end{example}

\subsection{Proof of the main results}
The proof combines three ingredients. Theorem~\ref{thm:recovery}
establishes ambient recovery in $O$, Proposition~\ref{prop:floor}
provides a pointwise lower bound for the temperature in $W$, and
Theorem~\ref{thm:main} converts this lower bound into fuel exhaustion.

We consider solutions of $(\Sigma)$ in the usual energy class, with $S$
given by \eqref{eq:Sintegral}.

\begin{proof}[Proposition~\ref{prop:outside}]
\emph{Step 1. The Robin problem.}
Testing the equation for $z$ with $\psi\in H^1(O)$ and integrating
by parts, we obtain
\[
 \langle\partial_t z,\psi\rangle+a_t(z,\psi)=0,\qquad
 z(\cdot,0)=(\widetilde T_0)^+|_O,
\]
where
\[
 a_t(u,\psi)=\epsilon\int_O\nabla u\cdot\nabla\psi\,dx
 +\int_O(v\cdot\nabla u+\kappa_O u)\psi\,dx
 +\epsilon k_0\int_\Gamma u\psi\,d\sigma .
\]
The last term follows from $\partial_{n_O}z=-k_0z$ on $\Gamma$ and
$\partial_\nu z=0$ on $\partial\Omega$. By the trace inequality and
the boundedness of $v$, the form is bounded on $H^1(O)$ uniformly in $t$.
Young's inequality gives
\[
 a_t(u,u)\ge\frac{\epsilon}{2}\|\nabla u\|_{L^2(O)}^2
 +\left(\kappa_O-\frac{\bar v^2}{2\epsilon}\right)\|u\|_{L^2(O)}^2
 +\epsilon k_0\|u\|_{L^2(\Gamma)}^2 .
\]
Thus $a_t$ is measurable in $t$ and coercive after a fixed shift
by the $L^2(O)$ inner product. Lions' theorem~\cite[Theorem~1.1]{arendt2014forms} gives a unique solution on every finite
interval, with $z\in L^2(0,\tau;H^1(O))$ and
$\partial_t z\in L^2(0,\tau;H^1(O)')$.

\emph{Step 2. Bounds on $z$.}
We first derive the comparison estimate used below. For $D=W,O$,
suppose that $(\partial_t+L_a)w\le Lw^+$ in $D$, with $a\in\mathbb R$
and $L\ge0$. Testing by $w^+$ and using
$\nabla w^+=\mathbf1_{\{w>0\}}\nabla w$, we obtain
\begin{align*}
 \frac12\frac{d}{dt}\|w^+\|_2^2+\epsilon\|\nabla w^+\|_2^2
 &\le (L-a)\|w^+\|_2^2-\int_D(v\cdot\nabla w^+)w^+\,dx
 +\epsilon\int_{\partial D}\partial_{n_D}w\,w^+\,d\sigma ,
\end{align*}
where $\|\cdot\|_2$ denotes the $L^2(D)$ norm. The time derivative follows
by time regularization, and the trace of $w^+$ is the positive part of
the trace of $w$. Since
\[
 \left|\int_D(v\cdot\nabla w^+)w^+\,dx\right|
 \le\epsilon\|\nabla w^+\|_2^2+\frac{\bar v^2}{4\epsilon}\|w^+\|_2^2,
\]
a nonpositive boundary term gives
\begin{equation}\label{eq:energy-test}
 \frac12\frac{d}{dt}\|w^+\|_2^2
 \le\left(L-a+\frac{\bar v^2}{4\epsilon}\right)\|w^+\|_2^2 .
\end{equation}
Hence, if $w(\cdot,s)\le0$, Gronwall's inequality gives $w(\cdot,t)\le0$
for all $t\ge s$.

Set $m(t)=Me^{-\kappa_Ot}$. Both $w=-z$ and $w=z-m$ satisfy
$(\partial_t+L_{\kappa_O})w=0$, $w(\cdot,0)\le0$ and
$\partial_\nu w=0$ on $\partial\Omega$. On $\Gamma$ we have
\[
 \partial_{n_O}w\,w^+=
 \begin{cases}
 -k_0(w^+)^2, & w=-z,\\
 -k_0(w^+)^2-k_0mw^+, & w=z-m .
 \end{cases}
\]
Thus \eqref{eq:energy-test} with $L=0$ yields $0\le z\le m$.

\emph{Step 3. Exterior temperature and fuel consumption.}
Let $w=\widetilde T_O-z$. Since $y\mapsto e^{-\gamma/y}/y$
attains its maximum at $y=\gamma$ on $(0,\infty)$,
$\widetilde r(y)\le y^+/(\gamma e)$. Using $S\le S_{O,*}$ and $z\ge0$,
we obtain
\begin{align*}
 (\partial_t+L_{AC})w
 &=AS\widetilde r(\widetilde T_O)-(AC-\kappa_O)z\\
 &\le (AC-\kappa_O)(\widetilde T_O^+-z)
 \le (AC-\kappa_O)w^+ .
\end{align*}
On $\Gamma$ where $w>0$, we have $\widetilde T_O>z\ge0$. Since $k_\Gamma\ge k_0$,
\[
 \partial_{n_O}w=-\beta_0-k_\Gamma\widetilde T_O+k_0z
 \le-\beta_0-k_0w .
\]
Consequently,
\[
 \epsilon\int_\Gamma\partial_{n_O}w\,w^+\,d\sigma
 \le-\epsilon k_0\int_\Gamma(w^+)^2\,d\sigma
  -\epsilon\beta_0(t)\int_\Gamma w^+\,d\sigma\le0 .
\]
Since $\partial_\nu w=0$ on $\partial\Omega$ and
$w(\cdot,0)=\widetilde T_0-(\widetilde T_0)^+\le0$ in $O$,
\eqref{eq:energy-test} with $a=AC$ and $L=AC-\kappa_O$ gives
$\widetilde T_O\le z$. Hence $0\le\widetilde T_O^+\le z$.

For $k_2\ge k_1\ge0$, let $w=z_{k_2}-z_{k_1}$. Then
$(\partial_t+L_{\kappa_O})w=0$ with zero initial data and homogeneous
Neumann condition on $\partial\Omega$. On $\Gamma$,
$\partial_{n_O}w=-k_2w-(k_2-k_1)z_{k_1}\le0$ wherever $w>0$.
Thus \eqref{eq:energy-test} gives $z_{k_2}\le z_{k_1}$.

By monotonicity of $\widetilde r$ and \eqref{eq:Sintegral}, for a.e.\
$x\in O$ and all $t\ge0$,
\[
 S(x,t)\ge S_0(x)\exp\!\left(-C_S\int_0^t
       \widetilde r(z(x,s))\,ds\right).
\]
Integrating $S_0-S(\cdot,t)$ over $O$ yields \eqref{eq:loss}, whose right-hand side is nonincreasing in $k_0$.
If $M=0$, then $z=0$ and $B_O(t)=0$ for all $t\ge0$.
If $\kappa_O>0$, then
$\widetilde r(z)\le M e^{-\kappa_O t}/(\gamma e)$, so
\[
 S(x,t)\ge S_0(x)\exp\!\left(-\frac{C_S M}{\gamma e\,\kappa_O}\right).
\]
\end{proof}

We next obtain a uniform bound for the temperature. By \eqref{eq:Sintegral},
$0\le S\le S_0$, so $M_*=\max\{\|\widetilde T_0\|_\infty,1/C\}$ is a supersolution
in $O$ since the source is at most $A$ and $\partial_{n_O}\widetilde T_O=-\beta_\Gamma\le0$ on $\Gamma$.
Applying \eqref{eq:energy-test} to $\widetilde T_O-M_*$ gives $\widetilde T_O\le M_*$
also in trace, whence $0\le\beta_\Gamma\le B:=\|\beta_0\|_\infty+
\bar k M_*$. On each domain choose a nonnegative
$\rho_D\in C^2(\overline D)$ with outward derivative $1$ on $\Gamma$
and zero on any other boundary component. One may take the negative
inward distance to $\Gamma$ cut off in a collar, plus a constant.
For $U_D=K+B\rho_D$, a sufficiently large constant $K\ge M_*$ gives
$-\epsilon\Delta U_D+v\cdot\nabla U_D+ACU_D\ge A$ uniformly in time.
Applying \eqref{eq:energy-test} to $\pm \widetilde T_D-U_D$ yields
$|\widetilde T_D|\le U_D$ on both domains.
Thus for some $D_0>0$ independent of time,
\begin{equation}\label{eq:uniform-T}
 \|\widetilde T(\cdot,t)\|_{L^\infty(\Omega)}\le D_0,\qquad t\ge0 .
\end{equation}
The estimate holds at each time by continuity in $L^2$.
The comparison and this bound also apply to any bounded nonnegative
measurable input $\beta_0$.

\begin{proof}[Theorem~\ref{thm:recovery}]
\emph{Step 1. The exact energy identity.}
Define
\[
 \mathcal E_O^+(t):=\frac12\|(\widetilde T_O(\cdot,t))^+\|_{L^2(O)}^2 .
\]
Write $u=(\widetilde T_O)^+$ and let $\|\cdot\|_2$ denote the $L^2(O)$ norm.
We differentiate $\mathcal E_O^+$ and use the temperature equation in $O$.
Here the chain rule gives
$\nabla(\widetilde T_O)^+=\mathbf 1_{\{\widetilde T_O>0\}}\nabla\widetilde T_O$
almost everywhere. Since $\partial O=\Gamma\cup\partial\Omega$,
$\partial_{n_O}\widetilde T_O=-\beta_0-k_\Gamma(\widetilde T_O|_\Gamma)^+$
on $\Gamma$, and $\partial_\nu\widetilde T_O=0$ on $\partial\Omega$,
testing by $u$ gives
\begin{align}\label{eq:recovery-energy}
 \dot{\mathcal E}_O^+(t)
 &=-\epsilon\|\nabla u\|_2^2-AC\|u\|_2^2
   -\int_O(v\cdot\nabla u)u\,dx
   +A\int_O S\widetilde r(\widetilde T_O)u\,dx \notag\\
 &\quad-\epsilon\int_\Gamma k_\Gamma u^2\,d\sigma
       -\epsilon\beta_0(t)\int_\Gamma u\,d\sigma .
\end{align}

\emph{Step 2. Bulk terms.}
Since $S(x,t)\le S_0(x)\le S_{O,*}$ and
$\widetilde r(z)z\le z^2/(\gamma e)$ for $z\ge0$, we obtain
\[
 A\int_O S\,\widetilde r(\widetilde T_O)(\widetilde T_O)^+\,dx
 \le\frac{A S_{O,*}}{\gamma e}\|(\widetilde T_O)^+\|_{L^2(O)}^2 .
\]
Under condition (ii), we estimate the transport term directly by Young's
inequality,
\[
 \left|\int_O(v\cdot\nabla u)u\,dx\right|
 \le\epsilon_1\|\nabla u\|_2^2+
    \frac{\bar v^2}{4\epsilon_1}\|u\|_2^2 .
\]

\emph{Step 3. The interface quadratic term.}
By Lemma~\ref{lem:gen-fried},
\[
\|(\widetilde T_O)^+\|_{L^2(O)}^2
\le C_F\left(
\|\nabla(\widetilde T_O)^+\|_{L^2(O)}^2
+\int_\Gamma\bigl((\widetilde T_O|_\Gamma)^+\bigr)^2\,d\sigma
\right).
\]
Hence
\[
 -(\epsilon-\epsilon_1)\|\nabla u\|_2^2
 \le -\frac{2(\epsilon-\epsilon_1)}{C_F}\mathcal E_O^+
      +(\epsilon-\epsilon_1)\int_\Gamma u^2\,d\sigma ,
 \qquad C_F=C_F(O,\Gamma).
\]
The gain condition in (ii) therefore ensures that the boundary
contribution in this estimate and the quadratic interface term in
\eqref{eq:recovery-energy} satisfy
\begin{equation}\label{eq:controlled-interface-sign}
 -\int_\Gamma(\epsilon k_\Gamma-\epsilon+\epsilon_1)u^2\,d\sigma\le0 .
\end{equation}
In particular, the constant gain \eqref{eq:gain} satisfies this inequality
for every $0<\epsilon_1\le\epsilon$.

\emph{Step 4. The prescribed heating term and positive-part decay.}
Since $\beta_0(t)\ge0$ and $(\widetilde T_O|_\Gamma)^+\ge0$,
\begin{equation}\label{eq:boundary-heating}
 -\epsilon\beta_0(t)\int_\Gamma(\widetilde T_O|_\Gamma)^+\,d\sigma\le0.
\end{equation}
The energy identity \eqref{eq:recovery-energy} and the estimates
above yield
\[
 \dot{\mathcal E}_O^+(t)\le-\alpha\mathcal E_O^+(t)
 \quad\text{under (ii).}
\]
Gronwall's inequality gives
\[
 \mathcal E_O^+(t)\le e^{-\alpha t}\mathcal E_O^+(0),\qquad t\ge0.
\]
Consequently,
\begin{equation}\label{eq:positive-exponential-decay}
 \|(\widetilde T_O(\cdot,t))^+\|_{L^2(O)}
 \le e^{-\alpha t/2}\|(\widetilde T_{0})^+\|_{L^2(O)},
 \qquad t\ge0.
\end{equation}
Under (i), Proposition~\ref{prop:outside} gives
$\|u(t)\|_\infty\le M e^{-\kappa_Ot}$.

For general bounded wind, convergence of $u$ follows from the finite
amount of fuel in $O$.
The source $f=S\widetilde r(\widetilde T_O)$ satisfies $0\le f\le1$ and
\[
 \int_s^t\|f(\tau)\|_2^2\,d\tau
 \le \int_s^t\!\int_O f\,dx\,d\tau
 =\frac{B_O(t)-B_O(s)}{C_S}.
\]
Since $B_O$ is nondecreasing and bounded by $\int_O S_0\,dx$, the right-hand side tends to zero as the lower limit of integration tends to infinity.

Let $D_0$ be as in \eqref{eq:uniform-T}. Fix $R>0$ and, for $t\ge R$, set $s=t-R$.
We subtract the spatially constant function $D_0e^{-AC(\tau-s)}$ from $\widetilde T_O(\tau)$
on $[s,t]$ and denote the difference by $q$. Then $q(s)\le0$.
The subtracted function solves the homogeneous bulk equation and has zero normal derivative.
Testing the equation for $q$ with $w=q^+$ gives, for $Y=\|w\|_2^2$,
\begin{align*}
 \tfrac12Y'+\epsilon\|\nabla w\|_2^2+AC Y
 &\le \bar v\|\nabla w\|_2\|w\|_2 + A\|f\|_2\|w\|_2 \\
 &\le \epsilon\|\nabla w\|_2^2+
 \left(\frac{\bar v^2}{4\epsilon}+\frac{AC}{2}\right)Y+
 \frac{A}{2C}\|f\|_2^2 ,
\end{align*}
since $-\epsilon\int_\Gamma\beta_\Gamma w\,d\sigma\le0$.
With $\mu=\bar v^2/(2\epsilon)-AC$, integration from $s$ gives
\begin{equation}\label{eq:finite-fuel}
 Y(t)\le\frac{A e^{\mu^+R}}{C C_S}\big(B_O(t)-B_O(t-R)\big).
\end{equation}
For fixed $R$ this tends to zero as $t\to\infty$. Thus
\[
 \limsup_{t\to\infty}\|u(t)\|_2\le |O|^{1/2}D_0 e^{-AC R}.
\]
Letting $R\to\infty$ proves convergence from above, with no sign restriction on $\kappa_O$.

\emph{Step 5. The negative part and ambient recovery.}
We construct a lower barrier for $\widetilde T_O$.
Let $\phi\in H^1(O)\cap L^\infty(O)$ be nonnegative and satisfy
\[
 L_{AC}\phi\ge0\quad\text{in }O,\qquad
 \partial_{n_O}\phi=1\quad\text{on }\Gamma,\qquad
 \partial_\nu\phi=0\quad\text{on }\partial\Omega
\]
in the variational sense. One may take $\rho_O$ from the proof of
\eqref{eq:uniform-T} plus a sufficiently large constant, since $AC>0$.
For $s\ge0$ set $b_s=\operatorname*{ess\,sup}_{\tau\ge s}\beta_0(\tau)$ and
\[
 \ell(x,t)=-b_s\phi(x)-D_0 e^{-AC(t-s)},\qquad t\ge s .
\]
By \eqref{eq:uniform-T}, $\ell(\cdot,s)\le\widetilde T_O(\cdot,s)$, and
\[
 (\partial_t+L_{AC})\ell=-b_s L_{AC}\phi
 \le0\le AS\widetilde r(\widetilde T_O).
\]
Set $w=\ell-\widetilde T_O$. On the part of $\Gamma$ where $w>0$,
we have $\widetilde T_O<\ell\le0$, so the feedback term vanishes and
$\partial_{n_O}w=\beta_0-b_s\le0$. Since $\partial_\nu w=0$ on
$\partial\Omega$, testing with $w^+$ as in \eqref{eq:energy-test} gives
$w\le0$. Hence
\begin{equation}\label{eq:restart}
 (\widetilde T_O(\cdot,t))^-\le b_s\phi+D_0 e^{-AC(t-s)},\qquad t\ge s.
\end{equation}
Taking $s=t/2$, we have $b_s=\beta_0(t/2)$ by monotonicity and continuity.
Since $\beta_0(t/2)\to0$, \eqref{eq:restart} and Step~4 give \textup{(P2)}.
Under (i) or (ii), they yield \eqref{eq:temesti} with
$\omega=\min\{AC/2,\kappa_O\}$ or $\omega=\min\{AC/2,\alpha/2\}$,
respectively. In (i) the estimate also holds in $L^\infty(O)$.
For bounded measurable nonnegative heating, the same argument gives
\textup{(P2)} whenever $b_s\to0$ as $s\to\infty$.
\end{proof}

\begin{proof}[Proposition~\ref{prop:floor}]
We introduce an auxiliary linear problem whose solution $\mathcal H$
will serve as a comparison function for $\widetilde T$.
This allows us to avoid dealing directly with the nonlinear reaction term
in the construction of the lower bound.
A global spatial subsolution of the auxiliary problem then gives the lower
bound throughout $W$.

\emph{Step 1. Auxiliary linear problem.}
Let $\mathcal H=\mathcal H(x,t)$ solve
\begin{equation}\label{eq:Heq}
\left\{
\begin{aligned}
 \partial_t\mathcal H
 &=\epsilon\Delta\mathcal H-v\!\cdot\!\nabla\mathcal H
 -AC\,\mathcal H &&\text{in }W\times(0,\infty),\\
 \partial_{n_W}\mathcal H&=\beta_0(t)
 &&\text{on }\Gamma\times(0,\infty),\\
 \mathcal H(x,0)&=\widetilde T_0(x)
 &&\text{in } W.
\end{aligned}
\right.
\end{equation}
The variational argument in Step~1 of the proof of
Proposition~\ref{prop:outside} applies with $O$ replaced by $W$,
$\kappa_O$ by $AC$ and $k_0=0$. The boundary forcing
$\psi\mapsto\epsilon\beta_0(t)\int_\Gamma\psi\,d\sigma$
is bounded on $H^1(W)$ by the trace inequality.

\emph{Step 2. Comparison with the auxiliary solution.}
We compare $\widetilde T$ with $\mathcal H$. The equations give
\[
 \partial_t(\widetilde T_W-\mathcal H)-
 \epsilon\Delta(\widetilde T_W-\mathcal H)
 +v\cdot\nabla(\widetilde T_W-\mathcal H)
 +AC(\widetilde T_W-\mathcal H)
 =AS\widetilde r(\widetilde T_W)\ge0,
\]
where we used $0\le S\le1$ and $\widetilde r\ge0$. Moreover, the
positive-part controller gives
\[
 \partial_{n_W}(\widetilde T_W-\mathcal H)
 = k_\Gamma(\widetilde T_O|_\Gamma)^+\ge0\qquad\text{on }\Gamma .
\]
Furthermore, from the initial conditions,
$\widetilde T_W(\cdot,0)=\mathcal H(\cdot,0)$.
Therefore, applying \eqref{eq:energy-test} to
$\mathcal H-\widetilde T_W$ gives
\begin{equation}\label{eq:stage1}
 \widetilde T_W(\cdot,t)\ge\mathcal H(\cdot,t)
 \qquad\text{for all }t\ge0 .
\end{equation}

\emph{Step 3. Global exponential barrier.}
The inequalities for $H$ in Proposition~\ref{prop:floor} mean that, for almost every $t$ and every
nonnegative $\varphi\in H^1(W)$,
\[
 \epsilon\int_W \nabla H\cdot\nabla\varphi\,dx+
 \int_W(v\cdot\nabla H+AC H)\varphi\,dx
 \le\epsilon\int_\Gamma\varphi\,d\sigma .
\]
Set $\underline{\mathcal H}(x,t)=\beta_0(t)H(x)-K_1e^{-ACt}$.
By the definition of $K_1$, $\underline{\mathcal H}(\cdot,0)\le\mathcal H(\cdot,0)$.
Since $\beta_0'\le0$ and $H\ge0$, we have
\[
 (\partial_t+L_{AC})\underline{\mathcal H}
 =\beta_0'H+\beta_0 L_{AC}H\le0,\qquad
 \partial_{n_W}\underline{\mathcal H}\le\beta_0=\partial_{n_W}\mathcal H .
\]
Thus \eqref{eq:energy-test} applied to $\underline{\mathcal H}-\mathcal H$
gives $\mathcal H\ge\underline{\mathcal H}$, and \eqref{eq:stage1}
yields \eqref{eq:floor}.

For any bounded wind one may take
\[
 H(x)=\frac{e^{\lambda(x_1-m)}}{\lambda},\qquad
 m=\sup_{x\in W}x_1,\qquad
 \lambda=\frac{\bar v+\sqrt{\bar v^2+4\epsilon AC}}{2\epsilon}.
\]
Indeed, setting $q(x)=e^{\lambda x_1}$ and $M_q=e^{\lambda m}$,
we have $H=q/(\lambda M_q)$ and
$L_{AC}H\le(-\epsilon\lambda^2+\bar v\lambda+AC)H=0$.
On $\Gamma$, the outward unit normal $n_W$ satisfies $(n_W)_1\le1$,
so
\[
 \partial_{n_W}H=\frac{q}{M_q}(n_W)_1\le1.
\]

\end{proof}

\begin{proof}[Theorem~\ref{thm:main}]
The Arrhenius rate is nondecreasing and takes values in $[0,1]$.
For $z>0$ its derivative equals $y^2e^{-y}/\gamma$ with $y=\gamma/z$.
The maximum occurs at $y=2$, so
\begin{equation}\label{eq:rate-lipschitz}
 |\widetilde r(z)-\widetilde r(w)|\le L_r|z-w|,
 \qquad L_r=\frac{4e^{-2}}{\gamma},\qquad z,w\in\mathbb R .
\end{equation}

Since $\widetilde r$ is nondecreasing with respect to $\widetilde T$,
for almost every $x\in F$ and almost every $s\ge0$, the interior bound
\eqref{eq:floor} and \eqref{eq:rate-lipschitz} give
\begin{align*}
 \widetilde r(\widetilde T_W(x,s))
 &\ge \widetilde r\big(c_T\beta_0(s)-K_1e^{-ACs}\big)\\
 &\ge \widetilde r(c_T\beta_0(s))-L_rK_1 e^{-ACs}.
\end{align*}
Therefore, for $t\ge0$, we have
\[
 \int_0^t\widetilde r\bigl(\widetilde T(x,s)\bigr)\,ds
 \ge\Phi_{c_T}(t)-\frac{L_rK_1}{AC}.
\]
The trajectory formula \eqref{eq:Sintegral}, this estimate, and the bound
$0\le S_0\le1$ give, for a.e.\ $x\in F$,
\[
 S(x,t)\le S_0(x)\,C_0\,\exp\Bigl(-C_S\Phi_{c_T}(t)\Bigr),
 \qquad C_0:=\exp(C_SD_H).
\]
This is \eqref{eq:fuel-rate}. If $F$ contains almost every initially
fueled point and $\Phi_{c_T}(t)\to\infty$, then $S=0$ almost everywhere in
$W\setminus F$ and the essential supremum satisfies
\[
 \|S(\cdot,t)\|_{L^\infty(W)}
 \le C_0\,\exp\Bigl(-C_S\Phi_{c_T}(t)\Bigr)\to0 .
\]
This proof requires no sign condition on $\kappa_W$ or $\kappa_O$.
\end{proof}
\section{The logarithmic threshold and the cost of recovery}\label{sec:sharp}

Theorem~\ref{thm:main} gives a sufficient condition for fuel exhaustion
in terms of a lower bound on the temperature in $W$. We now address the
converse question. How rapidly can the prescribed heating decay while
still exhausting the fuel in $W$, and how does this choice affect the
rate of recovery in $O$?

Throughout this section we assume that $v$ is independent of time, $\kappa_W,\kappa_O>0$, and
$0\le k_\Gamma\le\bar k<\infty$ is a prescribed measurable gain in
\eqref{eq:controller}. We retain the nonnegative, nonincreasing $C^1$
profile $\beta_0$ tending to zero.

For $a>0$ and $D=W,O$, consider the stationary problem
\[
 L_a q=0\quad\text{in }D,\qquad
 \partial_{n_D}q=1\quad\text{on }\Gamma,\qquad
 \partial_\nu q=0\quad\text{on }\partial D\setminus\Gamma .
\]

\begin{lemma}[Stationary responses]\phantomsection\label{lem:stationary}
This problem has a unique bounded weak solution $q_{D,a}\in H^1(D)$.
It is nonnegative and nonzero, and
$h_{\min}:=\operatorname*{ess\,inf}_W q_{W,AC}>0$.
\end{lemma}
\begin{proof}
With $\rho_D$ as in the proof of \eqref{eq:uniform-T}, the function
$q_{D,a}-\rho_D$ satisfies homogeneous Neumann conditions.
On $H^2(D)$ with these boundary
conditions, $-\epsilon\Delta+a$ is an isomorphism onto $L^2(D)$ by
Neumann regularity, and $v\cdot\nabla$ is compact into $L^2(D)$ by the
compact embedding of $H^2(D)$ into $H^1(D)$.
If $u$ is a bounded weak solution of the homogeneous problem, comparison
with $\pm\|u\|_\infty e^{-at}$ by \eqref{eq:energy-test} gives $u=0$ by letting $t\to\infty$.
Since $H^2(D)\subset L^\infty(D)$, the Fredholm alternative gives the
desired solution.
Similarly, comparison from below with $-\|q_{D,a}\|_\infty e^{-at}$
gives $q_{D,a}\ge0$, and testing the stationary equation with $1$
excludes $q_{D,a}=0$. In $W$, put $h=q_{W,AC}$. The explicit function
$H$ in the proof of Proposition~\ref{prop:floor} gives the lower bound
$h\ge H-\|H\|_\infty e^{-ACt}$ for every $t\ge0$ by comparison.
Thus $h\ge H$ and $h_{\min}>0$.
\end{proof}

\begin{remark}\phantomsection\label{rem:responses}
Write $h=q_{W,AC}$ and $g=q_{O,AC}$. The functions $h$ and $-g$ are the
steady temperature deviations in $W$ and $O$ for $\beta_\Gamma=1$ with
the reaction suppressed.
\end{remark}

We now estimate the error made by using these stationary responses
for time-dependent heating.

\begin{lemma}[Temperature bounds]\phantomsection\label{lem:sharp-bounds}
There are constants $K,\omega>0$ such that for all $t\ge0$,
\begin{align}
 -\beta_0(t/2)g-Ke^{-\omega t}
 &\le\widetilde T_O(\cdot,t)
 \le-\beta_0(t)g+Ke^{-\omega t},\label{eq:two-sided-O}\\
 \beta_0(t)h-Ke^{-\omega t}
 &\le\widetilde T_W(\cdot,t)
 \le\beta_0(t/4)h+K\beta_0(t/4)^2+Ke^{-\omega t} .
 \label{eq:sharp-upper}
\end{align}
\end{lemma}

\begin{proof}
We use the energy estimate \eqref{eq:energy-test} throughout and take $D_0$ as in
\eqref{eq:uniform-T}.
The estimate $\widetilde T_O^+\le M e^{-\kappa_O t}$ from
Proposition~\ref{prop:outside} also holds for the trace almost everywhere.
Hence, for almost every $\tau\ge s$,
\[
 \beta_0(\tau)\le\beta_\Gamma(\cdot,\tau)\le
 B(s):=\beta_0(s)+\bar k M e^{-\kappa_O s}.
\]

\emph{Exterior.}
Set $K_O=M+\beta_0(0)\|g\|_{L^\infty(O)}$.
The function $Y=-\beta_0(t)g+K_Oe^{-\kappa_O t}$ dominates the initial
data and has outward derivative $-\beta_0\ge-\beta_\Gamma$ on $\Gamma$.
Since $L_{AC}g=0$,
\[
 (\partial_t+L_{AC})Y
 =-\beta_0'g+(AC-\kappa_O)K_Oe^{-\kappa_O t}
 \ge A S\widetilde r(\widetilde T_O),
\]
where we used $\widetilde r(z)\le z^+/(\gamma e)$ and the exterior
positive-part bound. Since $\partial_\nu Y=0$ on $\partial\Omega$,
comparison gives $\widetilde T_O\le Y$. For the lower bound, apply
\eqref{eq:restart} with $\phi=g$ and $s=t/2$. Indeed, $g\ge0$,
$L_{AC}g=0$ and its normal derivatives are $1$ on $\Gamma$ and $0$
on $\partial\Omega$. Thus
$\widetilde T_O\ge-\beta_0(t/2)g-D_0e^{-ACt/2}$, proving \eqref{eq:two-sided-O}.

\emph{Interior.}
Proposition~\ref{prop:floor} with $H=h$ gives the lower bound.
To obtain the upper bound, we first take $p=q_{W,\kappa_W}$ and set
\[
 U(x,t)=B(s)p(x)+D_0 e^{-\kappa_W(t-s)},\qquad t\ge s.
\]
This function dominates the data at $s$, has outward derivative
$B(s)\ge\beta_\Gamma$, and satisfies
$(\partial_t+L_{AC})U=(AC-\kappa_W)U$.
Since $U\ge0$,
\[
 A S\widetilde r(\widetilde T_W)-(AC-\kappa_W)U
 \le (AC-\kappa_W)(\widetilde T_W-U)^+ .
\]
Comparison with $s=t/2$ therefore yields
\[
 \widetilde T_W(\cdot,t)\le
 J(t):=B(t/2)\|p\|_{L^\infty(W)}+D_0 e^{-\kappa_W t/2}.
\]
Since $J$ is nonincreasing, for all $t\ge s$ we can bound the reaction term
from above by $R(s)=A S_{W,*}\widetilde r(J(s))$.
A second comparison, now with $L_{AC}h=0$, gives
\[
 \widetilde T_W(\cdot,t)
 \le B(s)h+\frac{R(s)}{AC}+D_0 e^{-AC(t-s)} .
\]
Indeed, the right-hand side dominates the data at $s$, has source
$R(s)$ and has outward derivative $B(s)$. The bound
$u^2e^{-u}\le4e^{-2}$ for $u\ge0$, applied with $u=\gamma/z$ for $z>0$,
gives $\widetilde r(z)\le4e^{-2}z^2/\gamma^2$ for $z\ge0$.
With $s=t/2$ we therefore have
$R(t/2)\le K'(\beta_0(t/4)^2+e^{-\omega t})$ for some $K'>0$
and $\omega=\min\{\kappa_W,\kappa_O\}/4$.
Using $\beta_0(t/2)\le\beta_0(t/4)$ gives \eqref{eq:sharp-upper}
with a common $K$ in both estimates.
\end{proof}

Set
\[
 \ell(t)=\log(e+t),\qquad L=\limsup_{t\to\infty}\ell(t)\beta_0(t),
 \qquad E=\{x\in W:S_0(x)>0\}.
\]
Assume $|E|>0$ and put $h_*=\operatorname*{ess\,inf}_{E} h>0$.
The value of $h_*$ measures the smallest steady temperature rise per
unit of prescribed input on the initially fueled part of $W$, in the
absence of combustion. To compare heating profiles on the logarithmic
scale, we measure the thermal cost by the limit superior of
$\ell(t)\|\widetilde T_O(\cdot,t)\|_{L^2(O)}$.

\begin{theorem}[Local fuel depletion and sharp recovery cost]\phantomsection\label{thm:sharp}
For almost every $x\in E$,
\begin{equation}\label{eq:local-test}
 S(x,t)\longrightarrow0
 \quad\Longleftrightarrow\quad
 \int_0^\infty \widetilde r\big(h(x)\beta_0(t)\big)\,dt=\infty .
\end{equation}
The exterior recovery cost satisfies
\begin{equation}\label{eq:sharp-cost}
 \limsup_{t\to\infty}\ell(t)\|\widetilde T_O(\cdot,t)\|_{L^2(O)}
 =L\|g\|_{L^2(O)} .
\end{equation}
For $\beta_0=b/\ell$, $b>0$, \textup{(P1)} holds if and only if
$b\ge\gamma/h_*$. The choice $b=\gamma/h_*$ attains the minimum cost
$\gamma\|g\|_{L^2(O)}/h_*$ among all profiles in this section satisfying
\textup{(P1)}.
\end{theorem}

\begin{proof}
\emph{Local criterion.}
We show that the quadratic error in \eqref{eq:sharp-upper} changes
the Arrhenius rate by at most a constant factor.
Write $y=h(x)\beta_0(t/4)$ and $a=K/h_{\min}^2$.
Then $K\beta_0(t/4)^2\le a y^2$, and for $y>0$,
\[
 \frac{\widetilde r(y+a y^2)}{\widetilde r(y)}
 =\exp\!\left(\frac{\gamma a}{1+a y}\right)\le e^{\gamma a}.
\]
At $y=0$ both rates vanish. By monotonicity of $\widetilde r$ and
\eqref{eq:rate-lipschitz}, the bounds in \eqref{eq:sharp-upper} give
\[
 \widetilde r(h(x)\beta_0(t))-L_r K e^{-\omega t}
 \le\widetilde r(\widetilde T_W(x,t))
 \le e^{\gamma a}\widetilde r(h(x)\beta_0(t/4))+L_r K e^{-\omega t}.
\]
By Fubini's theorem these inequalities hold for almost every $x$ at
almost every time. The exponential terms are integrable, and replacing
$t$ by $t/4$ multiplies the integral over $[0,\infty)$ by four.
Equation~\eqref{eq:exhaust-iff} now gives \eqref{eq:local-test}.

If $Lh(x)<\gamma$, choose $d$ with $Lh(x)<d<\gamma$.
Eventually $h(x)\beta_0(t)\le d/\ell(t)$, so the integrand in
\eqref{eq:local-test} is at most $(e+t)^{-\gamma/d}$, which is integrable.
Thus, if fuel is exhausted almost everywhere on a measurable set $F\subseteq E$
of positive measure, then $L\,\operatorname*{ess\,inf}_F h\ge\gamma$.
In particular, \textup{(P1)} implies $Lh_*\ge\gamma$ by taking $F=E$.
Indeed, convergence in $L^\infty$ along integer times and monotonicity
of $S(x,\cdot)$ give depletion almost everywhere.

\emph{Recovery cost.}
By \eqref{eq:two-sided-O} and $g\ge0$,
\[
 \beta_0(t)\|g\|_{L^2(O)}-K|O|^{1/2}e^{-\omega t}
 \le \|\widetilde T_O(\cdot,t)\|_{L^2(O)}
 \le \beta_0(t/2)\|g\|_{L^2(O)}+K|O|^{1/2}e^{-\omega t}.
\]
Since $\ell(t)/\ell(t/2)\to1$, this proves \eqref{eq:sharp-cost},
including $L=\infty$. The necessary condition for \textup{(P1)} gives
the stated lower bound on cost.

\emph{Attainment.}
For $\beta_0=b/\ell$, the integrand in \eqref{eq:local-test} reduces to
$(e+t)^{-\gamma/(b h(x))}$, which gives
\begin{equation}\label{eq:local-sharp}
 S(x,t)\longrightarrow 0 \quad\Longleftrightarrow\quad b h(x)\ge\gamma
 \qquad\text{for a.e. }x\in E.
\end{equation}
If $b h_*\ge\gamma$, we apply Theorem~\ref{thm:main} on $E$ with $H=h$
and $c_T=h_*$. Since $\widetilde r(c_T\beta_0(t))\ge1/(e+t)$,
\eqref{eq:fuel-rate} yields
\[
 \|S(\cdot,t)\|_{L^\infty(W)}
 \le S_{W,*}\exp\!\left(\frac{C_S L_r K_1}{AC}\right)
       \left(\frac{e}{e+t}\right)^{C_S}.
\]
Here $S=0$ on $W\setminus E$. This uniform bound includes
the endpoint $b=\gamma/h_*$, for which \eqref{eq:sharp-cost} gives
the minimum. In fact, multiplying both estimates of
Lemma~\ref{lem:sharp-bounds} by $\ell(t)$ gives, for every $b>0$,
\[
 \ell(t)\widetilde T_W(\cdot,t)\longrightarrow b h
 \quad\text{in }L^\infty(W),\qquad
 \ell(t)\widetilde T_O(\cdot,t)\longrightarrow -b g
 \quad\text{in }L^\infty(O).
\]
\end{proof}

Every power law in Example~\ref{ex:power} has $L=0$, so the limiting
fuel is positive almost everywhere on $E$.
The same conclusion holds for a bounded nonnegative measurable schedule
that vanishes after $t_f<\infty$. To see this, we restart the problem at $t_f$
with the zero profile. By \eqref{eq:uniform-T}, the data at
this time are bounded, and the cooling margins can only increase as fuel is consumed.
Moreover, \eqref{eq:Sintegral} gives $S(x,t_f)\ge S_0(x)e^{-C_S t_f}$.
Thus the initially fueled set is unchanged up to null sets, and the
restarted problem has $L=0$.

\section{Numerical Results}\label{sec:numerics}
In this section, we illustrate the closed-loop behaviour predicted by
Theorems~\ref{thm:recovery} and~\ref{thm:main} in a concentric annular case.
The simulations use the wildfire model \eqref{eq:T}--\eqref{eq:S}.
For exterior ignition we compare three decaying heating profiles
with on/off heating and with three cases without prescribed heating.
We also consider ignition at the center of the disk.

\subsection{Configuration and verification of the hypotheses}
We use the concentric annular geometry
{\[
    \Omega=B_{30}(0),\qquad W=B_{15}(0),\qquad
    O=\Omega\setminus\overline W,
\]}
where $B_R(0)$ denotes the open disk of radius $R$ centered at the origin. The interface is $\Gamma=\partial W$, and the outer boundary is $\partial\Omega$.
The
initial temperature deviation is a Gaussian hot pulse located in $O$ on the
upwind side,
\[
    \widetilde T(x,0)=T_C\,\exp\Bigl(  -|x-\bar x|^2/(2w^2)\Bigr)\quad x\in O,
    \qquad \widetilde T(\cdot,0)=0\ \text{on }W,
\]
with peak {$T_C=200$}, width $w=3$, and center $\bar x=(-16,0)$.
Initially,  $S(\cdot,0)=1$ on $\Omega$. The constant wind $v=(2,0)$
pushes the pulse toward $\Gamma$.

The parameters used in the disk simulations are
listed in Table~\ref{tab:params}. We use dimensionless variables and
choose the parameters to illustrate fuel depletion and ambient recovery.
Since the equations are written in terms of the temperature deviation,
the value of $T_a$ fixes only the reference temperature.

\begin{table}[!htb]
\centering
\caption{Parameters and constants used in the disk experiments.}\label{tab:params}
\begin{tabular}{c c c c}
\hline
Symbol & Value & Symbol & Value \\
\hline
$R_{\mathrm{in}}$ & $15$ & $R_{\mathrm{out}}$ & $30$ \\
$A$ & $1$ & $C$ & $0.15$ \\
$C_S$ & $1$ & $\gamma$ & $20$ \\
$T_a$ & $300$ & $v$ & $(2,0)$ \\
$T_C$ & $200$ & $w$ & $3$ \\
$\epsilon$ & $40$ & $b$ in $\beta_0$ & $0.9$ \\
$k_\Gamma$ & $1$ & $c_T$ & $22.5$ \\
\hline
\end{tabular}
\end{table}

For this configuration, we have $\bar v=2$.
Since $S_0=1$, we have $S_{O,*}=1$.
Hence $\kappa_O=\kappa_W=0.15-1/(20e)>0$.
Applying the comparison argument
on the whole disk shows that the temperature returns exponentially to
ambient even in the uncontrolled case. We are therefore interested in how
much fuel is consumed on either side of $\Gamma$ during this transient.

Since $S_0=1$ also in the subsequent experiments, $B_D(t)/|D|$ gives
the fraction of the initial fuel consumed in $D$ up to time $t$.
For the disk we write $E_O(t)=\|\widetilde T_O(\cdot,t)\|_{L^2(O)}$.

Without control, we solve the model on the whole disk, allowing heat to
pass across $\Gamma$. With a passive layer, the temperatures on the two
sides of $\Gamma$ have separate traces and we set $\beta_\Gamma=0$.
In the controlled cases we take $k_\Gamma=1$ in \eqref{eq:controller}.
Setting $\beta_0=0$ gives the recovery feedback alone. To study the effect
of the prescribed heating on the rates of fuel depletion and exterior
recovery, we use the three profiles
\[
 \frac{0.9}{\log(e+t)},\qquad
 \frac{0.9}{\sqrt{\log(e+t)}},\qquad
 \frac{0.9}{\log\log(\exp(e)+t)} .
\]
{ These correspond to Examples~\ref{ex:log}, \ref{ex:sqrtlog}, and
\ref{ex:loglog}, respectively.}
We denote them by log, root-log and log-log in the figures and tables.
For comparison, we also consider an on/off input with $\beta_0=0.9$ for
$0\le t<20$ and $\beta_0=0$ thereafter, keeping the layer and the feedback
in place.

We now verify the hypotheses of Theorem~\ref{thm:main} and determine
the associated constants for the three decaying profiles.
Writing $r^2=x_1^2+x_2^2$, we choose
\[
 H(x)=23.5+\frac{r^2}{30}+\frac{x_1(r^2-675)}{2400}.
\]
On $\Gamma$ we have $r=15$ and $\partial_{n_W}H=1$. Completing the
square in $r^2/30-675r/2400$ and using $r\le15$, we obtain
$22.9<H<35.22$ in $W$. Moreover,
\[
 40\Delta H-2\partial_{x_1}H
 =\frac{16}{3}+\frac{2(675-3x_1^2-x_2^2)}{2400}
 \ge\frac{16}{3}>0.15 H.
\]
Thus $H$ satisfies the conditions of Proposition~\ref{prop:floor}.
With $c_T=22.5$ we obtain $p=\gamma/(0.9c_T)=80/81<1$ in
Example~\ref{ex:log}. Since the other two profiles decay more slowly,
Theorem~\ref{thm:main} gives uniform fuel depletion in $W$ in all three
cases. For the single logarithm, the lower bound $H$ gives the sufficient
condition $b\ge\gamma/c_T$, while the stationary solution $h$ gives the
exact threshold in Theorem~\ref{thm:sharp}.

\subsection{Ignition in the exterior}
\begin{table}[!htb]
\centering\caption{Fuel consumption and exterior recovery at $t=100$ for ignition
in $O$. The initial fuel masses in $W$ and $O$ are $225\pi$ and $675\pi$,
respectively.}\label{tab:disk}
\small
\begin{tabular}{lrrrrr}
\hline
Strategy & $B_W$ & $B_O$ & $100B_O/|O|$ & $\max_W S$ & $E_O$\\
\hline
No layer      &31.24 &92.57  &4.37& $1.00$ & $7.28\cdot10^{-5}$\\
Passive layer &0     &147.70 &6.97& $1.00$ & $9.23\cdot10^{-5}$\\
Feedback only &393.47&36.25  &1.71& $0.719$ & $1.06\cdot10^{-14}$\\
Log           &706.86&34.89  &1.65& $2.27\cdot10^{-5}$ & $105$\\
Root-log      &706.86&34.78  &1.64& $8.62\cdot10^{-13}$ & $224$\\
Log-log       &706.86&34.68  &1.64& $1.64\cdot10^{-17}$ & $310$\\
On/off        &706.85&34.66  &1.63& $1.95\cdot10^{-5}$ & $2.37\cdot10^{-3}$\\
\hline
\end{tabular}
\end{table}

\begin{figure}[!htb]
\centering\includegraphics[width=.96\linewidth]{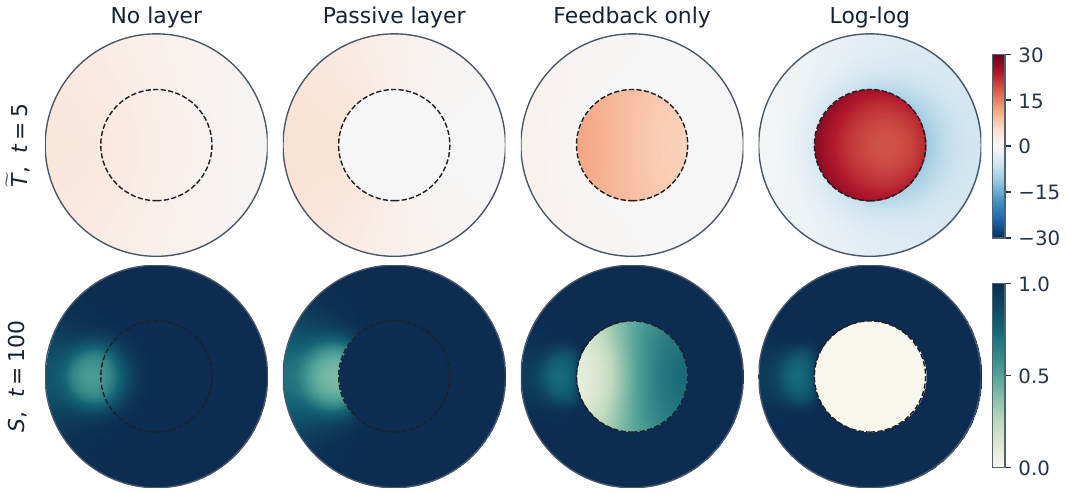}
\caption{Temperature deviation at $t=5$ (top) and remaining fuel
fraction at $t=100$ (bottom) for ignition in $O$. The dashed circle
indicates the interface $\Gamma$.}
\label{fig:diskfields}
\end{figure}

Figure~\ref{fig:diskfields} shows the temperature deviation and the
remaining fuel fraction for ignition in $O$. Without a layer, heat from the initial pulse reaches $W$.
Fuel is partially consumed in both $O$ and $W$ before the temperature returns toward ambient.
The passive layer confines the initial hot pulse to $O$.
In both cases $E_O(100)<10^{-4}$, but the fraction of fuel consumed in
$O$ increases from $4.37\%$ without a layer to $6.97\%$ with the passive
layer (Table~\ref{tab:disk}).

With recovery feedback, the gain $k_\Gamma$ makes the positive-part interface
term dissipative. The exterior temperature then returns toward ambient before
the fire consumes most of the surrounding fuel. Some fuel is consumed in
$W$, but it is not exhausted. At $t=100$, the exterior fuel loss is
$1.71\%$, while as much as $72\%$ of the initial fuel remains at some
points in $W$. With the full controller
\eqref{eq:controller}--\eqref{eq:gain}, the exterior recovers more slowly,
while the prescribed heating $\beta_0(t)$ sustains a positive temperature
deviation in $W$.

\begin{figure}[!htb]
\centering\includegraphics[width=.94\linewidth]{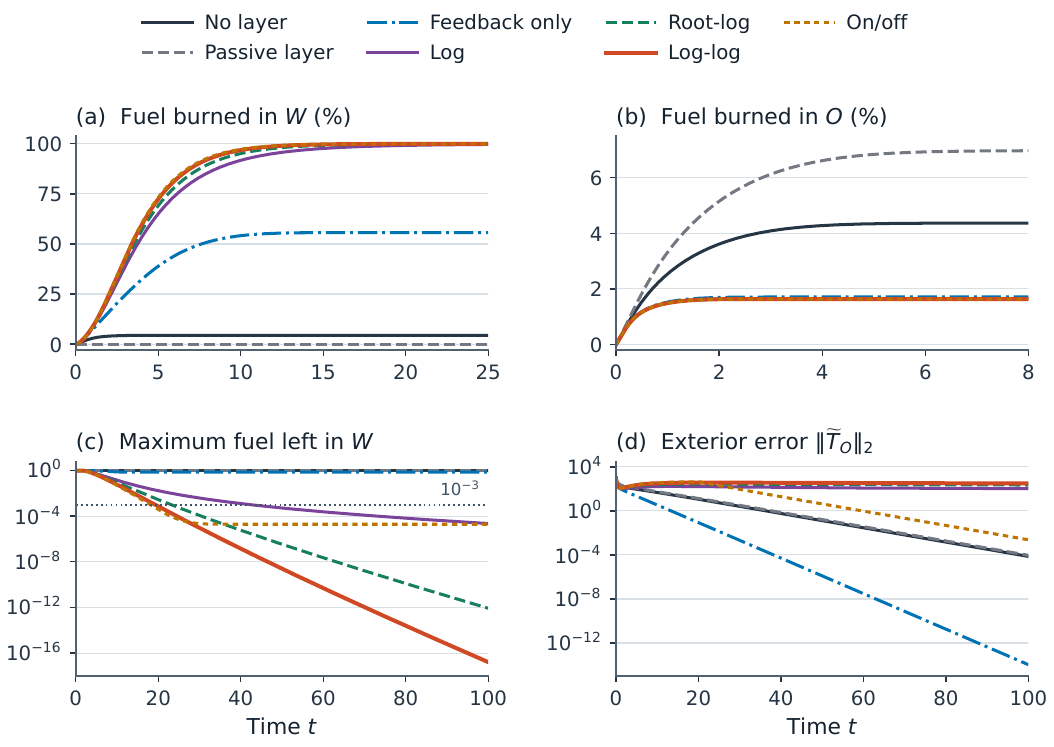}
\caption{Ignition in $O$. Panels (a) and (b) show the percentages of
fuel consumed in $W$ up to $t=25$ and in $O$ up to $t=8$, respectively.
The curves for the active controllers nearly coincide in (b).
Panels (c) and (d) show the maximum remaining fuel fraction in $W$ and
the exterior temperature error on logarithmic vertical scales.
The dotted line in (c) indicates the tolerance $10^{-3}$.}
\label{fig:diskcurves}
\end{figure}

Figure~\ref{fig:diskcurves}(c) shows the maximum remaining fuel fraction
in $W$. The three logarithmic profiles deplete the fuel in $W$ at
different rates. Depletion is fastest for the iterated-logarithm
profile and slowest for the single-logarithm profile.
For the log, root-log and log-log
profiles, the first recorded times at which $\max_W S\le10^{-3}$ are
$42.5$, $23.2$ and $19.25$, respectively. With the on/off input this
tolerance is first observed at $t=18.1$, before the heating is switched
off. In the three cases without prescribed heating, $\max_W S$ remains
above $10^{-3}$ at $t=100$. 
 
For a prescribed tolerance $0<\eta<1$, consider constant heating
$b>0$ up to time $t_f$. Applying the proof of Theorem~\ref{thm:main}
on $[0,t_f)$ with $F=W$ and taking $t\uparrow t_f$ in \eqref{eq:Sintegral} gives
\[
 \|S(\cdot,t_f)\|_{L^\infty(W)}\le\eta
 \quad\text{if}\quad
 t_f\ge\frac{D_H+C_S^{-1}\log(1/\eta)}{\widetilde r(c_Tb)} .
\]
Here $K_1=\|(bH-\widetilde T_0)^+\|_{L^\infty(W)}$ in $D_H$.
For $b=0.9$, $K_1\le0.9\cdot35.22$ gives $D_H<5.72$, so $t_f=34$
suffices to guarantee $\eta=10^{-3}$. The fuel cannot increase after the
switch. Since $b_{t_f}=0$ and $\kappa_O>0$, Proposition~\ref{prop:outside}
and \eqref{eq:restart} give exponential recovery after $t_f$.

Among the three decaying profiles, log-log heating gives the slowest exterior recovery (Figure~\ref{fig:diskcurves}(d)).
The heating supplied to $W$ is balanced by heat withdrawn from $O$ across
$\Gamma$. As a result, the temperature in $O$ may fall below ambient,
with the largest deviations near the interface. Since the recovery
functional is an $L^2$ norm, it measures the size of this deviation but
not its sign. Under log-log heating, the computed temperature is below
ambient throughout $O$ at $t=5$ (Figure~\ref{fig:diskfields}). At $t=100$ we have
$\max_W S<10^{-16}$, while the exterior temperature deviation ranges
from about $-11.16$ to $-4.41$.

The effect of switching off the heating can be seen by comparing the
on/off and log-log curves. At $t=20$ the exterior norm is larger for
the on/off input ($452$ compared with $371$). Once the prescribed heating
is switched off, the exterior temperature returns exponentially to ambient,
and by $t=100$ the corresponding norms are $2.37\cdot10^{-3}$ and $310$,
respectively. The totals $B_W(100)$ in Table~\ref{tab:disk} differ by
only $0.01$ to two decimal places. As $t\to\infty$, log-log heating
exhausts the fuel uniformly by Theorem~\ref{thm:main},
while the on/off input leaves a positive limiting fuel fraction almost
everywhere in $W$ by Section~\ref{sec:sharp}.

\subsection{Centered ignition}\label{sec:center}
We retain all parameters from Table~\ref{tab:params}, but move the center
of the initial Gaussian hot pulse to $\bar x=(0,0)$.
Here we prescribe $\widetilde T_0(x)=200\exp(-|x|^2/18)\mathbf{1}_W(x)$,
so that the temperature in $O$ is initially ambient.
For the passive layer, comparison with zero gives $\widetilde T_O\le0$.
For the controller, the same bound follows from Proposition~\ref{prop:outside}.
Thus $B_O(t)=0$ in both cases, and the feedback law reduces to $\beta_\Gamma=\beta_0$.

\begin{figure}[!htbp]
\centering\includegraphics[width=.84\linewidth]{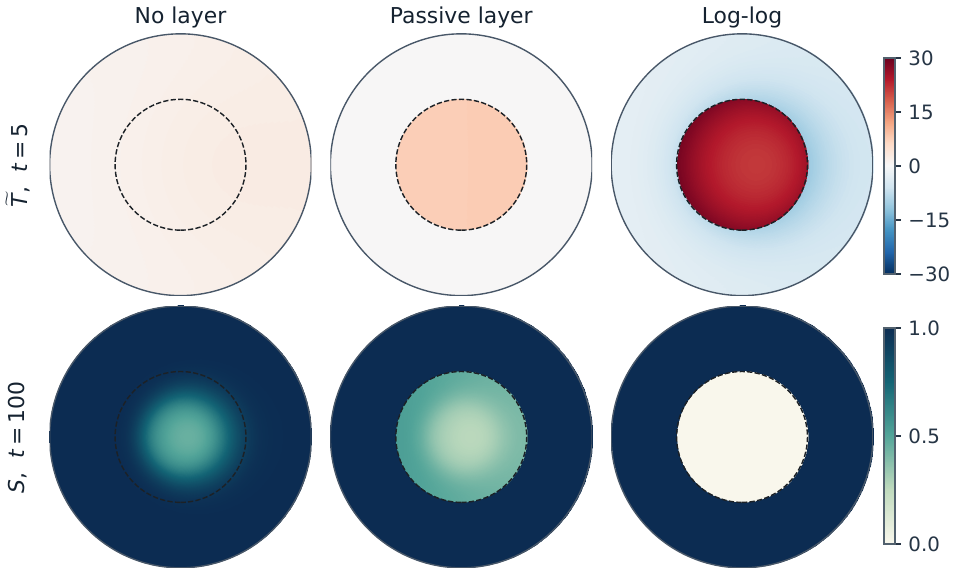}
\caption{Centered ignition. Temperature deviation at $t=5$ (top) and remaining fuel fraction at $t=100$ (bottom). The dashed circle marks $\Gamma$.}
\label{fig:centerfields}
\end{figure}

Figure~\ref{fig:centerfields} compares the three strategies for centered ignition.
At $t=100$ we obtain $(B_W,B_O)=(159.26,7.75)$ without a layer,
$(422.13,0)$ with a passive layer and $(706.86,0)$ with log-log heating.
The two cases with a layer preserve all
the exterior fuel, but the maximum remaining fuel fraction in $W$ is
$0.524$ to three decimal places with the passive layer and less than
$10^{-3}$ with log-log heating at $t=100$. In the latter case,
Theorem~\ref{thm:main} gives uniform depletion as $t\to\infty$.

\section{Conclusion and Discussion}\label{sec:conclusion}

We have formulated prescribed burning as an interface-control
problem for a coupled temperature--fuel wildfire model.
The proposed strategy creates a fuel-depleted region dynamically
while limiting the amount of fuel consumed in the exterior.
The control acts only through a conductively balanced Neumann flux
across the interface between the designated region and its exterior.
This flux combines a slowly decaying heating profile, which drives
fuel depletion, with a feedback term using the positive part of the
exterior temperature deviation at the interface, which supports recovery
of the exterior temperature.

The main result shows that these two objectives can be achieved simultaneously.
For bounded wind, the controller exhausts the fuel in the designated
region under the integral condition on the heating profile and
returns the exterior temperature to ambient.
The rates reveal a separation of time scales. Fuel depletion is governed
by the accumulated combustion induced by the heating profile, while the exterior
recovery bound depends on the decay of that profile. The admissibility
condition on the heating profile makes this tradeoff explicit.
For steady wind and sufficiently strong cooling in both regions,
inverse-logarithmic profiles mark the critical scale, whereas power-law
profiles decay too quickly to exhaust the fuel. For heating of the
form $b/\log(e+t)$, the critical amplitude $b=\gamma/h_*$ also gives
the least asymptotic thermal cost among nonincreasing profiles that
exhaust the fuel uniformly.

The constant-gain controller uses only the exterior temperature
at the interface and requires no wind measurements.
If the exterior is initially at or below ambient, all its fuel
is preserved. When a fire is already present in the exterior, the gain
enters explicitly into the upper bound on the amount of fuel consumed
there.

The numerical experiments illustrate the different effects of recovery
feedback and prescribed heating. In the disk with exterior ignition,
the fraction of exterior fuel consumed by $t=100$ is $4.37\%$ without a layer,
$6.97\%$ with a passive layer, and $1.71\%$ with recovery feedback alone. The three heating profiles give
distinct depletion rates and exterior temperature deviations, consistent
with the separation of time scales in the analysis. With the on/off
input, we first record $\max_W S\le10^{-3}$ at $t=18.1$. Once the
heating is switched off at $t=20$, the exterior temperature returns
exponentially to ambient. With centered ignition, both the passive layer
and log-log heating preserve all exterior fuel. At $t=100$, the maximum
remaining fuel fraction in $W$ is $0.524$ with the passive layer and
below $10^{-3}$ with log-log heating.

The present analysis assumes spatially distributed
interface actuation, a fixed fuel-depletion region, bounded wind, and a reduced Arrhenius combustion model. It also neglects effects such as
moisture variation, radiation, topography, atmosphere--fire coupling, and
measurement noise or delay. Natural extensions include localized or saturated
actuators, robust boundary feedback under noisy measurements, adaptive
estimation of reaction and transport parameters, and optimization of the
geometry and placement of the fuel-depletion region. Incorporating actuator
energy constraints would also lead to an optimization problem balancing
fuel-depletion time, exterior thermal impact, and total intervention effort.

\section{Appendix}
\subsection{Proof of Lemma~\ref{lem:gen-fried}}
\label{proof:gen-fried}
\begin{proof}
Let $u\in H^1(D)$ and set $\bar u:=|D|^{-1}\int_D u\,dx$.
Since $D$ is bounded and connected, the mean-zero Poincar\'e
inequality gives
\begin{equation}\label{eq:appendix-mean-zero-poincare}
    \|u-\bar u\|_{L^2(D)}
    \le C_P\|\nabla u\|_{L^2(D)}.
\end{equation}
The compactness argument in the proof of
\cite[Sec.~5.8.1, Thm.~1]{evans2010partial} applies here since
$H^1(D)$ embeds compactly into $L^2(D)$ on a bounded Lipschitz domain.
As $\bar u$ is constant, $\nabla(u-\bar u)=\nabla u$, and hence
\[
    \|u-\bar u\|_{H^1(D)}^2
    =\|u-\bar u\|_{L^2(D)}^2+\|\nabla u\|_{L^2(D)}^2
    \le (C_P^2+1)\|\nabla u\|_{L^2(D)}^2.
\]
The trace theorem on the Lipschitz domain $D$ therefore yields
\[
    \|u-\bar u\|_{L^2(\Gamma_1)}
    \le \|u-\bar u\|_{L^2(\partial D)}
    \le C_{\mathrm{tr}}\|u-\bar u\|_{H^1(D)}
    \le C_0\|\nabla u\|_{L^2(D)},
\]
where $C_0:=C_{\mathrm{tr}}\sqrt{C_P^2+1}$.
To control the mean, use $\bar u=u-(u-\bar u)$ on $\Gamma_1$.
The triangle inequality gives
\[
    |\Gamma_1|^{1/2}|\bar u|
    \le \|u\|_{L^2(\Gamma_1)}
    +\|u-\bar u\|_{L^2(\Gamma_1)}
    \le \|u\|_{L^2(\Gamma_1)}
    +C_0\|\nabla u\|_{L^2(D)}.
\]
Since $|\Gamma_1|>0$, we may divide by $|\Gamma_1|^{1/2}$.
Thus,
\begin{equation}\label{eq:appendix-mean-bound}
    |\bar u|\le |\Gamma_1|^{-1/2}
    \bigl(\|u\|_{L^2(\Gamma_1)}+C_0\|\nabla u\|_{L^2(D)}\bigr).
\end{equation}
The Poincar\'e inequality \eqref{eq:appendix-mean-zero-poincare} and
the mean-value bound \eqref{eq:appendix-mean-bound} give
\begin{align*}
    \|u\|_{L^2(D)}
    &\le \|u-\bar u\|_{L^2(D)}+|D|^{1/2}|\bar u|\\
    &\le \left(C_P+C_0\sqrt{\frac{|D|}{|\Gamma_1|}}\right)
    \|\nabla u\|_{L^2(D)}
    +\sqrt{\frac{|D|}{|\Gamma_1|}}\|u\|_{L^2(\Gamma_1)}\\
    &\le C(D,\Gamma_1)
    \bigl(\|\nabla u\|_{L^2(D)}+\|u\|_{L^2(\Gamma_1)}\bigr).
\end{align*}
Here we may take
\[
    C(D,\Gamma_1):=
    \max\left\{
    C_P+C_{\mathrm{tr}}\sqrt{C_P^2+1}
    \sqrt{\frac{|D|}{|\Gamma_1|}},\,
    \sqrt{\frac{|D|}{|\Gamma_1|}}
    \right\}>0.
\]
Squaring and using $(a+b)^2\le 2(a^2+b^2)$ proves
\eqref{eq:gen-fried}, with $C_F=2C(D,\Gamma_1)^2$.
\end{proof}

\setlength{\bibsep}{1.5pt plus 0.5pt}
\bibliographystyle{unsrt}
\bibliography{ref}
\end{document}